\documentclass[nomarks]{dmtcs-episciences}

\usepackage{amsmath,amssymb,amsthm}
\usepackage{tikz}
\usetikzlibrary{arrows.meta,backgrounds,calc,decorations.pathreplacing,fit,positioning}

\usepackage[round]{natbib}

\newtheorem{theorem}{Theorem}[section]
\newtheorem{lemma}[theorem]{Lemma}

\newtheorem{corollary}[theorem]{Corollary}

\theoremstyle{definition}
\newtheorem{definition}[theorem]{Definition}
\newtheorem{example}[theorem]{Example}
\theoremstyle{remark}
\newtheorem{remark}[theorem]{Remark}

\title[Asymptotically Sharp Bounds for Zero-Cyclic Equalization]
{Asymptotically Sharp Bounds for Zero-Cyclic Equalization of Binary Words}
\author{Haruyuki Kawabe\affiliationmark{1}}
\affiliation{Technology Research and Innovation, BIPROGY Inc., Japan}

\begin{document}
\maketitle

\begin{abstract}
We study simultaneous insertion of zeros into two binary words of equal length and Hamming weight, to make the resulting words equal up to cyclic rotation.
Using cyclic $0$-gap vectors, we formulate the problem as an integral transport problem on a directed multigraph.
For binary words $u,v\in\{0,1\}^n$ of common Hamming weight $w \geq 1$, we show that the minimum number
$K_0(u,v)$ of zeros that must be inserted into each word satisfies $K_0(u,v) \leq (w-1)(n-w)$.
The case $w = 0$ is trivial.
For $w\geq 1$, we give an $O(nw)$-time algorithm that recovers an insertion vector satisfying this bound, together with an explicit family whose lower bound matches the quadratic leading term of the upper bound.
Consequently, the worst-case minimum insertion number is $n^2/4+O(n)$, so the leading constant $1/4$ is optimal.
\end{abstract}

\section{Introduction}
\label{sec:introduction}

For cyclic words, insertion operations raise the question of whether two words can be made identical up to rotation.
Here, simultaneous insertion means applying the same insertion vector to both words.
This question arises naturally in card-based cryptography, where a random cut applies an unknown cyclic rotation to a row of face-down cards.
\citet{shinagawaNuida2026} introduced cyclic equalizability in this setting, namely, the property that two words can be made cyclically equivalent by suitable insertions.
For binary words, cyclic equalizability under unrestricted insertion, where both symbols may be inserted, is characterized by equality of the Hamming weights.

\citet{thongjarast2026} studied the more restrictive model in which only $0$s can be inserted and proved that the equality of Hamming weights remains necessary and sufficient. 
That work gives an explicit construction and derives a coarse polynomial upper bound on the common output length, but leaves open the worst-case behavior of the minimum number of insertions.

The present paper addresses this quantitative optimization problem for binary words.
For binary words $u,v\in\{0,1\}^n$ of equal Hamming weight, let $K_0(u,v)$ denote the minimum number of $0$s inserted into each word in a simultaneous insertion that makes the two words cyclically equivalent (see Definition~\ref{def:simultaneous-insertion}), and put $L_0(u,v)=n+K_0(u,v)$.
For each $n\geq 1$, define the worst-case minimum number of inserted $0$s by
\[
M_0(n) = \max_{\substack{u,v\in\{0,1\}^n\\ \operatorname{wt}(u)=\operatorname{wt}(v)}} K_0(u,v).
\]
We refer to the problem of determining $K_0(u,v)$ and $M_0(n)$ as zero-cyclic equalization.

The key structural result of this paper is that for every pair of binary words of equal Hamming weight, there exists a cyclic alignment for which the associated transport multigraph is strongly connected. 
We formulate simultaneous 0-insertion as an integral flow problem on this multigraph and use strong connectivity to route the gap discrepancy, obtaining $K_0(u,v) \leq (w-1)(n-w)$.
An explicit family asymptotically matches the resulting worst-case quadratic bound, and the proof yields an $O(nw)$-time construction attaining the upper bound.

The following theorem gives the global upper bound and the corresponding bound on the common output length.

\begin{theorem}[Global quadratic insertion and common output length]
\label{thm:global-bound}
Let $n\geq 1$, and let $u,v\in\{0,1\}^n$ have the same Hamming weight.
Then
\[
K_0(u,v) \leq \left\lfloor\frac{(n-1)^2}{4}\right\rfloor.
\]
Consequently,
\[
L_0(u,v) \leq n+\left\lfloor\frac{(n-1)^2}{4}\right\rfloor.
\]
\end{theorem}

The proof uses the cyclic $0$-gaps between consecutive $1$s. 
For a fixed alignment, each original position determines a directed edge from a gap of $v$ to a gap of $u$, and simultaneous insertion becomes an integral flow on the resulting transport multigraph. 
After choosing an alignment for which this multigraph is strongly connected, the gap discrepancy can be routed along directed paths of length at most $w-1$, resulting in the bound $(w-1)(n-w)$.

By interchanging $0$s and $1$s, Theorem~\ref{thm:global-bound} also yields the corresponding bounds for $1$-insertion; see Corollary~\ref{cor:one-insertion}.

\section{Related Work}
\label{sec:related-work}

Cyclic equivalence is the usual conjugacy relation on words; see \citep{lothaire1997} for background.
Two words with the same Parikh vector are said to be Abelian equivalent; see \citep{ficiPuzynina2023} for a survey.

The connection with card-based cryptography arises from protocols based on random cuts.
Card-based secure computation goes back at least to den Boer’s five-card trick~\citep{denBoer1990}.
Later, a general formal model was given by \citet{mizukiShizuya2014}.
Protocols using random cuts as their only shuffle include finite-runtime XOR and copy protocols~\citep{toyodaMiyaharaMizukiSone2020, koyamaToyodaMiyaharaMizuki2021}.

\citet{shinagawaNuida2026} introduced cyclic equalizability and established the characterization for the unrestricted-insertion model.
\citet{thongjarastPasipholRuangwises2026} extended the unrestricted-insertion model to finite alphabets, characterizing the equalizability by the equality of Parikh vectors.

\citet{thongjarast2026} proved the corresponding feasibility characterization for the binary $0$-only model and gave an explicit construction.
That construction also exploits the distribution of $0$s between successive occurrences of $1$, using an encoding over the alphabet $\{A,B,X,O\}$ and an arc-based construction.

In the present work, the same gap information is organized through cyclic $0$-gap vectors, which leads to a minimum-cost flow characterization of $K_0(u,v)$.
To the best of our knowledge, neither this characterization nor the quadratic leading term of $M_0(n)$ has appeared previously.
Unlike the earlier feasibility construction, the transport formulation keeps track of the number of inserted symbols as a unit-cost flow objective, which permits both exact optimization via minimum-cost flow and the sharp quadratic leading constant derived below.
    
\section{Definitions and cyclic gap vectors}
\label{sec:definitions}

For a directed multigraph $G$, let $V(G)$ and $E(G)$ denote its vertex set and edge set, respectively.
Each edge $e \in E(G)$ has a tail $\operatorname{tail}(e) \in V(G)$ and a head $\operatorname{head}(e) \in V(G)$, and we write $e = (i,j)$ when $\operatorname{tail}(e) = i$ and $\operatorname{head}(e) = j$; distinct edges may have the same tail and head.
The length of a directed path is its number of edges.
A loop is an edge whose tail and head coincide; the multigraphs considered here may contain loops.

Throughout, $n\geq 1$ and the positions are indexed by $\mathbb{Z}_n = \mathbb{Z}/n\mathbb{Z}$.
Two words of equal length are \emph{cyclically equivalent}, written $z\sim_{\mathrm{cyc}} z'$, if one is a cyclic rotation of the other.

For a binary word $z$, let $\operatorname{wt}(z)$ denote its Hamming weight.
For a vector $x = (x_t)_{t\in\mathbb{Z}_n}\in{\mathbb{Z}_{\geq 0}}^n$, define
\[
\operatorname{wt}(x) = \sum_{t\in\mathbb{Z}_n} x_t.
\]

\begin{definition}[Simultaneous insertion]
\label{def:simultaneous-insertion}
For a binary word $z = (z_t)_{t\in\mathbb{Z}_n}\in\{0,1\}^n$ and an insertion vector $x = (x_t)_{t\in\mathbb{Z}_n}\in{\mathbb{Z}_{\geq 0}}^n$, define
\[
I_x(z) = z_0 0^{x_0}z_1 0^{x_1}\cdots z_{n-1}0^{x_{n-1}}
\]
and
\[
I_x^{(1)}(z) = z_0 1^{x_0}z_1 1^{x_1}\cdots z_{n-1}1^{x_{n-1}}.
\]
We call the indices $t\in\mathbb{Z}_n$ the original positions.
The same insertion vector $x$ is applied to both words.
Thus, for each original position $t$, exactly $x_t$ copies of the relevant inserted symbol, namely $0$ for $I_x$ and $1$ for $I_x^{(1)}$, are placed immediately after position $t$ in each word.

For binary words $u,v\in\{0,1\}^n$ of equal Hamming weight, define
\[
K_0(u,v) = \min_{x\in{\mathbb{Z}_{\geq 0}}^n} \left\{ \operatorname{wt}(x) : I_x(u) \sim_{\mathrm{cyc}} I_x(v) \right\}
\]
and
\[
K_1(u,v) = \min_{x\in{\mathbb{Z}_{\geq 0}}^n} \left\{ \operatorname{wt}(x) : I_x^{(1)}(u) \sim_{\mathrm{cyc}} I_x^{(1)}(v) \right\}.
\]
Finally, put $L_0(u,v) = n+K_0(u,v)$.
\end{definition}

By \citet{thongjarast2026}, the sets in the definitions of $K_0(u,v)$ and $K_1(u,v)$ are nonempty, so both minima are attained; this also follows from Theorem~\ref{thm:global-bound} and Corollary~\ref{cor:one-insertion} below.

If two binary words of length $n$ both have Hamming weight $0$, then both words are $0^n$ and do not require insertion.
We therefore use the gap-vector and transport-multigraph constructions only when the common Hamming weight is positive.

Assume now that $z\in\{0,1\}^n$ has Hamming weight $w = \operatorname{wt}(z)\geq 1$.
Index its $1$s by $0,1,\ldots,w-1$ from left to right, that is, in increasing order of their positions in $\{0,\ldots,n-1\}$.
Let $\gamma(z) = (\gamma_0,\ldots,\gamma_{w-1})$ be the cyclic $0$-gap vector of $z$, where $\gamma_i$ is the number of $0$s strictly between the $i$th $1$ and the next $1$ in cyclic order.
We call this possibly empty block of $0$s the $i$th gap of $z$.
Thus, $\sum_i\gamma_i = n-w$.


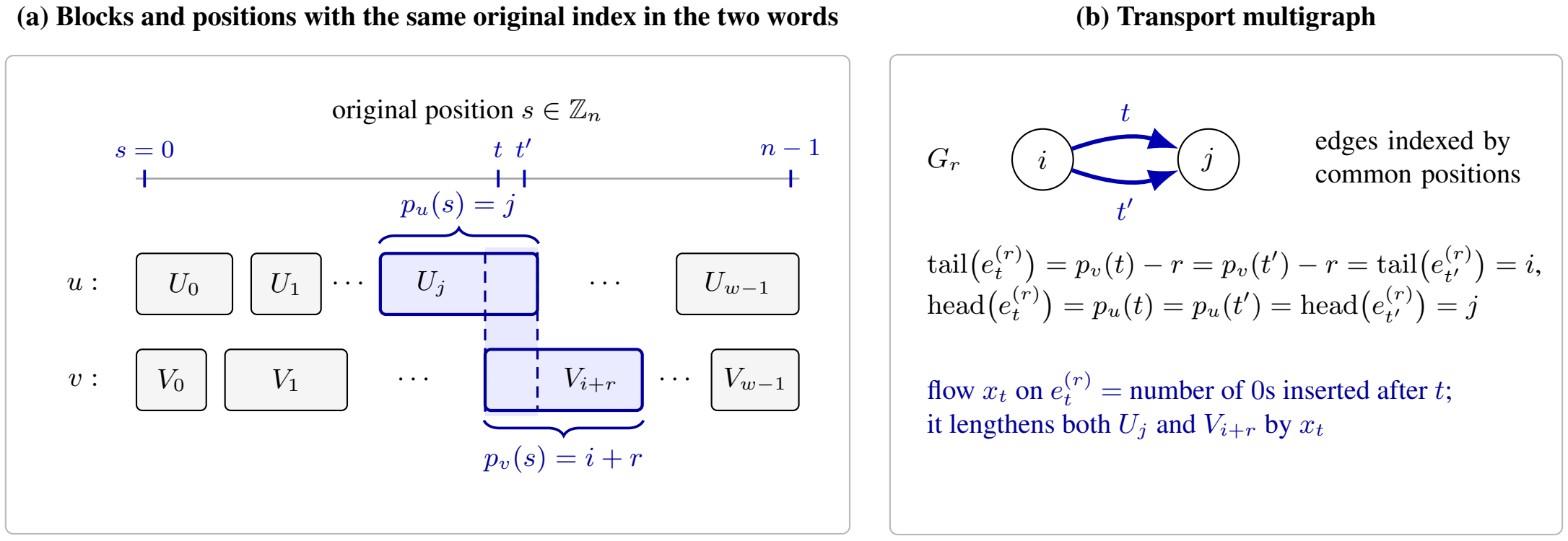
\begin{figure}[t]
\centering
\begin{tikzpicture}[
    scale=0.8,
    transform shape,
    font=\small,
    >=Latex,
    block/.style={
        draw,
        rounded corners=1.5pt,
        minimum width=8mm,
        minimum height=7mm,
        inner sep=1.5pt,
        fill=gray!8
    },
    selectedblock/.style={
        block,
        minimum width=18mm,
        minimum height=7mm,
        fill=blue!8,
        draw=blue!60!black,
        line width=0.8pt
    },
    vertex/.style={
        circle,
        draw,
        minimum size=7mm,
        inner sep=0pt,
        fill=white
    },
    frame/.style={
        draw=gray!55,
        rounded corners=2pt,
        inner sep=3mm
    },
    highlightededge/.style={
        ->,
        blue!70!black,
        line width=1.1pt
    },
    positionaxis/.style={
        gray!70,
        line width=0.5pt
    }
]


\coordinate (uLevel) at (0,1.15);
\coordinate (vLevel) at (0,0.05);

\coordinate (UjCenter) at (33mm,1.15);
\coordinate (VirCenter) at (45mm,0.05);

\coordinate (overlapLeft) at (36mm,0);
\coordinate (overlapRight) at (42mm,0);

\coordinate (tPosition)
    at ($(overlapLeft)!0.25!(overlapRight)$);

\coordinate (tPrimePosition)
    at ($(overlapLeft)!0.75!(overlapRight)$);



\coordinate (leftBlockEdge) at (-4mm,1.15);

\node[
    block,
    minimum width=11mm,
    anchor=west
] (U0) at (leftBlockEdge) {$U_0$};

\node[
    block,
    minimum width=8mm,
    right=2mm of U0
] (U1) {$U_1$};

\node[
    selectedblock,
    anchor=center
] (Uj) at (UjCenter) {};

\node[
    anchor=center,
    inner sep=0pt
] (UjLabel)
    at ($(Uj.west)!.5!(overlapLeft |- Uj.west)$)
    {$U_j$};

\node[
    block,
    minimum width=14mm,
    anchor=east
] (Uw) at (72mm,1.15) {$U_{w-1}$};

\node[
    anchor=center
] (Udots)
    at ($(U1.east)!0.5!(Uj.west)$)
    {$\cdots$};

\node[
    anchor=center
] (UdotsTwo)
    at ($(Uj.east)!0.5!(Uw.west)$)
    {$\cdots$};

\node[
    anchor=east
] (ulabel)
    at ($(U0.west)+(-3mm,0)$)
    {$u:$};

\draw[
    decorate,
    decoration={
        brace,
        amplitude=4pt
    },
    blue!60!black,
    line width=0.7pt
]
    ($(Uj.north west)+(0,1mm)$)
    --
    ($(Uj.north east)+(0,1mm)$);

\node[
    anchor=south,
    text=blue!60!black
] (pulabel)
    at ($(Uj.north)+(0,2.6mm)$)
    {$p_u(s)=j$};


\node[
    block,
    minimum width=8mm,
    anchor=west
] (V0) at (leftBlockEdge |- vLevel) {$V_0$};

\node[
    block,
    minimum width=14mm,
    right=2mm of V0
] (V1) {$V_1$};

\node[
    selectedblock,
    anchor=center
] (Vir) at (VirCenter) {};

\node[
    anchor=center,
    inner sep=0pt
] (VirLabel)
    at ($(Vir.east)!.5!(overlapRight |- Vir.east)$)
    {$V_{i+r}$};

\node[
    block,
    minimum width=10mm,
    anchor=east
] (Vw)
    at ($(Uw.east |- vLevel)$)
    {$V_{w-1}$};

\node[
    anchor=center
] (Vdots)
    at ($(V1.east)!0.5!(Vir.west)$)
    {$\cdots$};

\node[
    anchor=center
] (VdotsTwo)
    at ($(Vir.east)!0.5!(Vw.west)$)
    {$\cdots$};

\node[
    anchor=east
] (vlabel)
    at ($(V0.west)+(-3mm,0)$)
    {$v:$};

\draw[
    decorate,
    decoration={
        brace,
        amplitude=4pt,
        mirror
    },
    blue!60!black,
    line width=0.7pt
]
    ($(Vir.south west)+(0,-1mm)$)
    --
    ($(Vir.south east)+(0,-1mm)$);

\node[
    anchor=north,
    text=blue!60!black
] (pvlabel)
    at ($(Vir.south)+(0,-2.6mm)$)
    {$p_v(s)=i+r$};


\begin{scope}[on background layer]
\fill[
    blue!25,
    opacity=0.35
]
    ($(overlapLeft |- Uj.north)+(0,0.5mm)$)
    rectangle
    ($(overlapRight |- Vir.south)+(0,-0.5mm)$);
\end{scope}

\draw[
    blue!55!black,
    densely dashed,
    line width=0.6pt
]
    (overlapLeft |- Uj.north)
    --
    (overlapLeft |- Vir.south);

\draw[
    blue!55!black,
    densely dashed,
    line width=0.6pt
]
    (overlapRight |- Uj.north)
    --
    (overlapRight |- Vir.south);


\coordinate (positionAxisLeft)
    at ($(U0.north west)+(0,8.5mm)$);

\coordinate (positionAxisRight)
    at ($(Uw.north east)+(0,8.5mm)$);

\draw[
    positionaxis
]
    (positionAxisLeft)
    --
    (positionAxisRight);

\node[
    anchor=south,
    font=\small
] (positionExplanation)
    at ($(positionAxisLeft)!0.5!(positionAxisRight)+(0,5mm)$)
    {original position $s\in\mathbb{Z}_n$};

\draw[
    blue!70!black,
    line width=0.7pt
]
    ($(tPosition |- positionAxisLeft)+(0,-1mm)$)
    --
    ($(tPosition |- positionAxisLeft)+(0,1mm)$);

\draw[
    blue!70!black,
    line width=0.7pt
]
    ($(tPrimePosition |- positionAxisLeft)+(0,-1mm)$)
    --
    ($(tPrimePosition |- positionAxisLeft)+(0,1mm)$);

\draw[
    blue!70!black,
    line width=0.7pt
]
    ($(positionAxisLeft)+(1mm,-1mm)$)
    --
    ($(positionAxisLeft)+(1mm,1mm)$);

\draw[
    blue!70!black,
    line width=0.7pt
]
    ($(positionAxisRight)+(-1mm,-1mm)$)
    --
    ($(positionAxisRight)+(-1mm,1mm)$);

\node[
    anchor=south,
    font=\footnotesize,
    text=blue!70!black
]
    at ($(positionAxisLeft)+(1mm,1.2mm)$)
    {$s=0$};

\node[
    anchor=south,
    font=\footnotesize,
    text=blue!70!black
] (tPositionLabel)
    at ($(tPosition |- positionAxisLeft)+(0,1.2mm)$)
    {$t$};

\node[
    anchor=south,
    font=\footnotesize,
    text=blue!70!black
] (tPrimePositionLabel)
    at ($(tPrimePosition |- positionAxisLeft)+(0,1.2mm)$)
    {$t'$};

\node[
    anchor=south,
    font=\footnotesize,
    text=blue!70!black
]
    at ($(positionAxisRight)+(-1mm,1.2mm)$)
    {$n-1$};


\coordinate (Aleft)
    at ($(ulabel.west)+(-2mm,0)$);

\coordinate (Aright)
    at ($(Uw.east)+(2mm,0)$);

\coordinate (Atop)
    at ($(positionAxisLeft)+(0,5mm)$);

\coordinate (Abottom)
    at ($(pvlabel.south)+(0,-2mm)$);

\node[
    frame,
    fit=(Aleft)(Aright)(Atop)(Abottom)
        (ulabel)(vlabel)
        (U0)(Uw)(V0)(Vw)
        (Uj)(Vir)
        (UjLabel)(VirLabel)
        (positionAxisLeft)(positionAxisRight)
        (positionExplanation)
        (pulabel)(pvlabel)
        (tPositionLabel)
        (tPrimePositionLabel),
    name=panelA
] {};

\node[
    anchor=south,
    font=\small\bfseries
]
    at ($(panelA.north)+(0,1.5mm)$)
    {(a) Blocks and positions with the same original index in the two words};


\coordinate (Borigin)
    at ($(panelA.east)+(12mm,0)$);

\coordinate (BgraphCenterX)
    at ($(Borigin)+(17mm,0)$);

\coordinate (BtextCenterX)
    at ($(Borigin)+(40mm,0)$);

\coordinate (BGrLevel) 
    at ($(Borigin |- panelA.north)+(0,-12mm)$);


\node[
    font=\small\bfseries,
    anchor=east
] (Grtitle)
    at ($(BgraphCenterX |- BGrLevel)+(-15mm,0)$)
    {$G_r$};

\node[
    vertex,
    anchor=center
] (Gi)
    at ($(BgraphCenterX |- BGrLevel)+(-7mm,0)$)
    {$i$};

\node[
    vertex,
    anchor=center
] (Gj)
    at ($(BgraphCenterX |- BGrLevel)+(12mm,0)$)
    {$j$};

\draw[
    highlightededge,
    bend left=20
]
    (Gi)
    to node[above=0.6mm] {$t$}
    (Gj);

\draw[
    highlightededge,
    bend right=20
]
    (Gi)
    to node[below=0.6mm] {$t'$}
    (Gj);

\node[
    anchor=west,
    align=left,
    text width=24mm,
    font=\small
] (paralleltext)
    at ($(BtextCenterX |- BGrLevel)$)
    {edges indexed by\\common positions};

\node[ 
    anchor=north west, 
    align=left, 
    font=\small 
] (edgerule) 
    at ($(Grtitle.west |- Gi.south)+(0,-5mm)$)
    {$\operatorname{tail}\bigl(e_t^{(r)}\bigr) = p_v(t)-r = p_v(t')-r = \operatorname{tail}\bigl(e_{t'}^{(r)}\bigr) = i$,\\ 
    $\operatorname{head}\bigl(e_t^{(r)}\bigr) = p_u(t) = p_u(t') = \operatorname{head}\bigl(e_{t'}^{(r)}\bigr) = j$}; 
    
\node[
    anchor=north west,
    align=left,
    font=\small,
    text=blue!60!black 
] (flowtext)
    at ($(edgerule.south west)+(0,-3mm)$) 
    {flow $x_t$ on $e_t^{(r)}$ $=$ number of $0$s inserted after $t$;\\
    it lengthens both $U_j$ and $V_{i+r}$ by $x_t$};


\coordinate (Bleft)
    at ($(Grtitle.west)+(-3mm,0)$);

\coordinate (Bright)
    at ($(paralleltext.east)+(3mm,0)$);

\path 
    let \p1 = (panelA.south),
        \p2 = ($(flowtext.south)+(0,-3mm)$),
        \p3 = (Bleft) 
    in 
    coordinate (Bbottomleft) at ({\x3},{min(\y1,\y2)});

\coordinate (Btopright)
    at (Bright |- panelA.north);

\coordinate (BtitleCenter)
    at ($(Bleft)!0.5!(Bright)$);

\draw[
    draw=gray!55,
    rounded corners=2pt
]
    (Bbottomleft)
    rectangle
    (Btopright);

\node[
    anchor=south,
    font=\small\bfseries
]
    at ($(BtitleCenter |- panelA.north)+(0,1.5mm)$)
    {(b) Transport multigraph};

\end{tikzpicture}

\caption{
From positions with the same original index in the two words to the transport multigraph. 
The position axis is common to $u$ and $v$, and $U_k = 10^{\alpha_k}$ and $V_k = 10^{\beta_k}$ denote the blocks consisting of the $k$th $1$ and its following $0$-gap. 
The displayed block widths and the choice of the starting position $s = 0$ are schematic; in general, $|U_k| = 1+\alpha_k$ and $|V_k| = 1+\beta_k$ need not be equal. 
In~(a), the shaded overlap consists of the positions satisfying $p_u(s) = j$ and $p_v(s) = i+r$, and its cardinality is the number of edges from $i$ to $j$ in $G_r$. 
The marked positions $t$ and $t'$ induce the two parallel edges shown in~(b).
The flow $x_t$ on the edge $e_t^{(r)}$ is the number of $0$s inserted after position $t$, which lengthens both $U_j$ and $V_{i+r}$ by $x_t$.
}
\label{fig:transport}
\end{figure}

For each original position $t\in\mathbb{Z}_n$, let $p_z(t)\in\mathbb{Z}_w$ be the index of the occurrence of $1$ whose following gap contains an insertion made after position $t$.
Equivalently, $p_z(t)$ is the index of the most recent occurrence of $1$ at or before $t$ in cyclic order.
We call $p_z$ the gap-index map of $z$.

Let $u,v\in\{0,1\}^n$ have the same Hamming weight $w = \operatorname{wt}(u) = \operatorname{wt}(v) \geq 1$, and write $\alpha = \gamma(u)$ and $\beta = \gamma(v)$.
An alignment is an element $r\in\mathbb{Z}_w$ that pairs the $i$th gap of $u$ with the $(i+r)$th gap of $v$, where all gap indices are taken modulo $w$.
For an alignment $r\in\mathbb{Z}_w$, define the directed edge
\[
e_t^{(r)} = \bigl(p_v(t)-r,\, p_u(t)\bigr).
\]
We say that the position $t$ induces the edge $e_t^{(r)}$.

For an alignment $r\in\mathbb{Z}_w$, let $G_r$ be the directed multigraph on the vertex set $\mathbb{Z}_w$ whose edges are $e_t^{(r)}$ for $t\in\mathbb{Z}_n$, one edge for each original position; edges with distinct indices are treated as distinct, so $G_r$ may have parallel edges.
Vertex labels and gap indices are elements of $\mathbb{Z}_w$, and all arithmetic on them is performed modulo $w$.
Thus, $p_u(t) = \operatorname{head}(e_t^{(r)})$ and $p_v(t) = \operatorname{tail}(e_t^{(r)})+r$.
We refer to $G_r$ as the transport multigraph associated with the alignment $r$.

For an alignment $r\in\mathbb{Z}_w$, define the gap-discrepancy vector $d^{(r)} = (d_i^{(r)})_{i\in\mathbb{Z}_w}$ by 
\[
d_i^{(r)} = \beta_{i+r}-\alpha_i.
\]
For a directed multigraph $G = (V,E)$ and an integer vector $d = (d_i)_{i\in V}$, a nonnegative integral flow $f\colon E \to \mathbb{Z}_{\geq 0}$ is called feasible for the demand vector $d$ if
\[
\sum_{\operatorname{head}(e)=i} f(e) - \sum_{\operatorname{tail}(e)=i} f(e) = d_i \qquad \text{for every }i\in V.
\]
We refer to these equations as the balance equations.
Here, $d_i > 0$ is the demand at the vertex $i$, while $d_i < 0$ represents a supply of $-d_i$ units.
We measure the cost of a flow by assigning unit cost to every edge of $G_r$.
Accordingly, the cost of a nonnegative integral flow $f$ in $G_r$ is defined by
\[
\operatorname{cost}(f) = \sum_{e\in E(G_r)} f(e).
\]
A loop contributes equally to the inflow and outflow of its vertex and therefore does not affect the balance equations.
Hence, deleting the flow on a loop preserves the feasibility and does not increase the cost.
Since the edges of $G_r$ are indexed by the original positions, we identify a nonnegative integral flow on $G_r$ with its edge-value vector $x = (x_t)_{t\in\mathbb{Z}_n}$, which is precisely an insertion vector.
Under this identification, $x_t$ is the flow on $e_t^{(r)}$, and
\[
\operatorname{cost}(x) = \sum_{t\in\mathbb{Z}_n} x_t = \operatorname{wt}(x).
\]

\begin{lemma}[Insertion--flow equivalence]
\label{lem:insertion-flow-equivalence}
Let $u,v\in\{0,1\}^n$ have the same Hamming weight $w \geq 1$, and write $\alpha=\gamma(u)$ and $\beta=\gamma(v)$.
Fix an alignment $r\in\mathbb{Z}_w$ and an insertion vector $x\in{\mathbb{Z}_{\geq 0}}^n$, regarded as a nonnegative integral flow on $G_r$.
Then the following are equivalent:
\begin{enumerate}
\item The cyclic $0$-gap vectors of $I_x(u)$ and $I_x(v)$ agree with offset $r$; that is, for every $i\in\mathbb{Z}_w$, the $i$th gap of $I_x(u)$ equals the $(i+r)$th gap of $I_x(v)$, where the occurrences of $1$ in $I_x(u)$ and $I_x(v)$ keep their indices from $u$ and $v$.
\item The flow $x$ on $G_r$ is feasible for the demand vector $d^{(r)}$.
\end{enumerate}
\end{lemma}
\begin{proof}
Inserting $0$s preserves both the number and the cyclic order of the occurrences of $1$, so the indices of $u$ and $v$ carry over to $I_x(u)$ and $I_x(v)$.
The $x_t$ zeros inserted after position $t$ lie in the gap following the most recent occurrence of $1$ at or before $t$.
Hence, they increase the $p_u(t)$th gap of $u$ and the $p_v(t)$th gap of $v$ by $x_t$.
Since $p_u(t) = \operatorname{head}(e_t^{(r)})$, and since $p_v(t) = i+r$ if and only if $\operatorname{tail}(e_t^{(r)}) = i$, the $i$th gap of $I_x(u)$ and the $(i+r)$th gap of $I_x(v)$ have lengths
\[
\alpha_i+\sum_{\operatorname{head}(e_t^{(r)})=i} x_t \qquad\text{and}\qquad \beta_{i+r}+\sum_{\operatorname{tail}(e_t^{(r)})=i} x_t,
\]
respectively.
These lengths agree for every $i\in\mathbb{Z}_w$ if and only if $x$ satisfies the balance equation with demand $d^{(r)}_i$ at every vertex $i$.
This proves the equivalence of the two conditions.
\end{proof}

\begin{figure}[t]
\centering
\begin{tikzpicture}[
    font=\small,
    >=Latex,
    vertex/.style={
        circle,
        draw,
        minimum size=8mm,
        inner sep=0pt,
        fill=white
    },
    support/.style={
        ->,
        gray!70,
        line width=0.7pt
    },
    flow/.style={
        ->,
        red!70!black,
        line width=1.4pt
    },
    frame/.style={
        draw=gray!50,
        rounded corners=2pt
    }
]
\coordinate (LNW) at (-0.3,4.8);
\coordinate (LSE) at (5.7,0.0);
\coordinate (RNW) at (6.2,4.8);
\coordinate (RSE) at (11.3,0.0);

\draw[frame]
    (LNW) rectangle (LSE);

\draw[frame]
    (RNW) rectangle (RSE);


\node[
    anchor=west
] at (0.55,4.28)
    {$u=001011$};

\node[
    anchor=west
] at (0.55,3.90)
    {$v=000111$};

\node[
    anchor=east
] at (5.0,4.09)
    {$r=2$};


\node[
    anchor=north,
    inner sep=0pt
] at (2.70,3.46) {%
    \begin{tabular}{|c|c|c|c|}
        \hline
        $t$
        & $p_u(t)$
        & $p_v(t)$
        & $e_t^{(2)}$
        \\
        \hline
        $0$ & $2$ & $2$ & $0 \to 2$\\
        $1$ & $2$ & $2$ & $0 \to 2$\\
        $2$ & $0$ & $2$ & $0 \to 0$\\
        \textcolor{red!70!black}{$3$}
        & \textcolor{red!70!black}{$0$}
        & \textcolor{red!70!black}{$0$}
        & \textcolor{red!70!black}{$1 \to 0$}
        \\
        \textcolor{red!70!black}{$4$}
        & \textcolor{red!70!black}{$1$}
        & \textcolor{red!70!black}{$1$}
        & \textcolor{red!70!black}{$2 \to 1$}
        \\
        $5$ & $2$ & $2$ & $0 \to 2$\\
        \hline
    \end{tabular}
};


\node[
    font=\small\bfseries,
    anchor=north
] at (8.75,4.58)
    {Transport multigraph $G_2$};

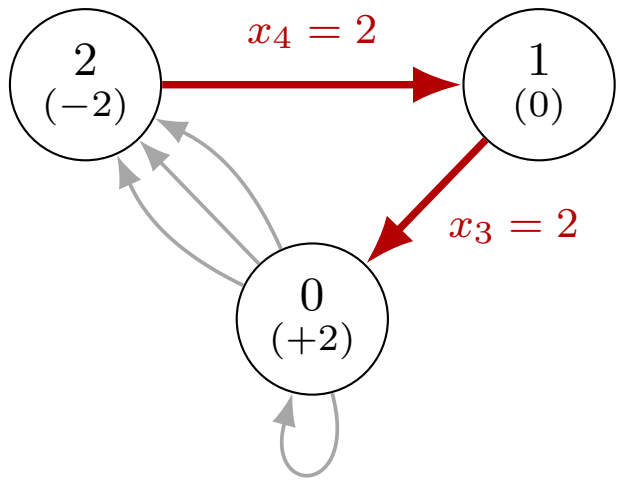
\node[vertex, minimum size=10mm, align=center]
    (v0) at (8.75,1.45)
    {$0$\\[-1.2mm]\scriptsize $(+2)$};

\node[vertex, minimum size=10mm, align=center]
    (v1) at (10.25,3.00)
    {$1$\\[-1.2mm]\scriptsize $(0)$};

\node[vertex, minimum size=10mm, align=center]
    (v2) at (7.25,3.00)
    {$2$\\[-1.2mm]\scriptsize $(-2)$};


\draw[support]
    (v0)
    to[bend left=20]
    node[
        pos=0.45,
        left=1.5mm,
        text=gray!70!black,
        font=\footnotesize,
        inner sep=1pt
    ] {}
    (v2);
    
\draw[support]
    (v0)
    --
    node[
        pos=0.45,
        left=1.5mm,
        text=gray!70!black,
        font=\footnotesize,
        inner sep=1pt
    ] {}
    (v2);

\draw[support]
    (v0)
    to[bend right=20]
    node[
        pos=0.45,
        left=1.5mm,
        text=gray!70!black,
        font=\footnotesize,
        inner sep=1pt
    ] {}
    (v2);

\draw[support]
    (v0) edge[
        loop below,
        looseness=7
    ] node[
        right=1mm,
        text=gray!70!black,
        font=\footnotesize,
        inner sep=1pt
    ] {} 
    (v0);


\draw[flow]
    (v1)
    --
    node[
        pos=0.70,
        right=2.5mm,
        text=red!70!black,
        font=\footnotesize,
        inner sep=1pt
    ] {$x_3=2$}
    (v0);

\draw[flow]
    (v2)
    --
    node[
        pos=0.50,
        above=1.8mm,
        text=red!70!black,
        font=\footnotesize,
        inner sep=1pt
    ] {$x_4=2$}
    (v1);


\node[
    anchor=north,
    align=center
] at (5.5,-0.30)
{%
$I_x(u)
=
0010\textcolor{red!70!black}{00}1\textcolor{red!70!black}{00}1
\;\sim_{\mathrm{cyc}}\;
0001\textcolor{red!70!black}{00}1\textcolor{red!70!black}{00}1
=
I_x(v)$
};

\end{tikzpicture}

\caption{
The insertion--flow correspondence for $u = 001011$ and $v = 000111$ with alignment $r = 2$.
For each original position $t$, the table shows $p_u(t)$, $p_v(t)$, and the edge $e_t^{(2)} = (p_v(t)-2,p_u(t))$ of $G_2$.
Writing $\alpha = \gamma(u)$ and $\beta = \gamma(v)$, the gap discrepancy at vertex $i$ is $d_i = \beta_{i+r}-\alpha_i$, with indices taken modulo $w$; the parenthesized value below the vertex index is $d_i$.
The three parallel edges from $0$ to $2$ are induced by $t = 0,1,5$, and the loop at $0$ is induced by $t = 2$.
The highlighted edges $2 \to 1$ and $1 \to 0$, induced by $t=4$ and $t=3$, carry two units of flow each, and all other edges carry zero flow; thus $x_3=x_4=2$ and all other components of $x$ are zero.
The resulting words are cyclically equivalent, with the inserted $0$s shown in red.
}
\label{fig:insertion-flow-example}
\end{figure}

Figure~\ref{fig:insertion-flow-example} illustrates the insertion--flow correspondence of Lemma~\ref{lem:insertion-flow-equivalence} for the pair considered later in Example~\ref{ex:lower-bound}.

\begin{corollary}[Minimum-cost flow characterization]
\label{cor:minimum-flow-characterization}
Let $u,v\in\{0,1\}^n$ have the same Hamming weight $w\geq 1$, and let $\alpha = \gamma(u)$ and $\beta = \gamma(v)$.
For each $r\in\mathbb{Z}_w$, put $d_i^{(r)} = \beta_{i+r}-\alpha_i$.
Then
\[
K_0(u,v) = \min_{r\in\mathbb{Z}_w} \min\left\{\operatorname{cost}(x) : x\text{ is a feasible integral flow on }G_r\text{ with demand vector }d^{(r)}\right\},
\]
where the inner minimum is defined as $+\infty$ if no feasible flow exists.
\end{corollary}

\begin{proof}
A binary word containing at least one $1$ is determined up to cyclic rotation by its cyclic sequence of $0$-gap lengths, since it is recovered from any occurrence of $1$ by successively writing $1$ followed by the prescribed number of $0$s.
Moreover, a cyclic rotation carrying $I_x(u)$ to $I_x(v)$ maps occurrences of $1$ to occurrences of $1$ and preserves their cyclic order, and hence maps the $i$th $1$ to the $(i+r)$th $1$ for some $r\in\mathbb{Z}_w$.
Therefore, $I_x(u)\sim_{\mathrm{cyc}} I_x(v)$ if and only if condition~(1) of Lemma~\ref{lem:insertion-flow-equivalence} holds for some $r\in\mathbb{Z}_w$.
For each fixed $r$, Lemma~\ref{lem:insertion-flow-equivalence} shows that the insertion vectors satisfying condition~(1) are exactly the feasible integral flows on $G_r$ with demand vector $d^{(r)}$.
Under the identification above, their weight equals their cost.
Minimizing first over these flows for each fixed $r$ and then over all $r\in\mathbb{Z}_w$ gives the stated formula.
\end{proof}

For each fixed alignment $r$, the minimization over feasible flows on $G_r$ is a standard uncapacitated minimum-cost-flow problem with integral vertex demands and unit edge costs.
For every $r\in\mathbb{Z}_w$, we have 
\[
\sum_{i\in\mathbb{Z}_w} d^{(r)}_i = 0, 
\] 
since both $\alpha$ and $\beta$ have coordinate sum $n-w$. 
Since each $G_r$ has $w$ vertices and $n$ unit-cost edges, Corollary~\ref{cor:minimum-flow-characterization} gives a polynomial-time exact algorithm for computing $K_0(u,v)$ by solving a minimum-cost-flow problem for each of the $w$ alignments.
This exact algorithm is distinct from the $O(nw)$ construction in Section~\ref{sec:algorithm}.

For the upper bound, it suffices to find an alignment for which $G_r$ is strongly connected and then route the gap discrepancy in this graph. 
These two ingredients are provided by Lemmas~\ref{lem:strongly-connected-shift} and~\ref{lem:balanced-routing}, respectively.

\section{Strong connectivity of the transport multigraph}

We now show that an alignment can always be chosen so that the resulting transport multigraph is strongly connected.
The proof uses a lattice-path representation of the two words.

\begin{lemma}[Existence of an alignment with a strongly connected transport multigraph]
\label{lem:strongly-connected-shift}
Let $u,v\in\{0,1\}^n$ have the same Hamming weight $w\geq 1$.
Then $G_r$ is strongly connected for some $r\in\mathbb{Z}_w$.
\end{lemma}

\begin{proof}
The claim is immediate for $w = 1$, so assume that $w\geq 2$.
Throughout the proof, $r'$ denotes an alignment for the normalized gap indexing introduced below, while $r$ denotes the corresponding alignment for the original gap indexing.

Let
\[
R = \{t\in\mathbb{Z}_n:(u_t,v_t)\neq(0,0)\}
\]
be the set of non-common-zero positions.
Since $w\geq 1$, the set $R$ is nonempty.
For every $t\notin R$, let $s\in R$ be the nearest preceding position in cyclic order.
Then $p_u(t) = p_u(s)$ and $p_v(t) = p_v(s)$.
Thus, for every alignment, the edges induced by $t$ and $s$ are parallel.
Deleting parallel copies of an edge does not change which vertices are reachable from which, so it suffices to consider the edges induced by the positions in $R$.

For each $t\in R$, classify the bit pair $(u_t,v_t)$ as
\[
P = (1,0),\qquad N = (0,1),\qquad\text{or} \qquad C = (1,1).
\]
These three types correspond to lattice steps with  displacement vectors $(1,0)$, $(0,1)$, and $(1,1)$, respectively.
Their contributions to the height $a-b$ are therefore $1$, $-1$, and $0$.
Since $u$ and $v$ have the same Hamming weight, the numbers of $P$-steps and $N$-steps are equal, so the resulting cyclic sequence of height increments has sum zero.

List the positions in $R$ in increasing order as $t_1,\ldots,t_m$, let $h_k$ be the height increment of $t_k$, and put $S_0 = 0$ and $S_k = h_1+\cdots+h_k$ for $1\leq k\leq m$.
Choose $k\in\{1,\ldots,m\}$ such that $S_k$ is minimum, and cut the cyclic order immediately after $t_k$.
This is the standard minimum-prefix-sum argument used by the cycle lemma \citep{dvoretzkyMotzkin1947}, except that we allow zero increments contributed by $C$-steps in addition to the usual $\pm 1$ increments.
Because the total sum is zero, every prefix sum after the cut is an original prefix sum minus the chosen minimum, including those that cross the cyclic boundary.
Thus, every prefix sum of the resulting sequence is nonnegative.
Hence, the corresponding lattice path from $(0,0)$ to $(w,w)$ satisfies $a\geq b$ at every lattice point $(a,b)$.
We call $a-b$ the height of $(a,b)$; the points of height zero are precisely those on the diagonal $a = b$.

For each $t\in R$, let $(a_t,b_t)$ be the terminal lattice point of the step corresponding to $t$.
Reindex the occurrences of $1$ in each word by $0,\ldots,w-1$ in the order in which they appear in the linear order of $R$ starting immediately after the cut, and let $p'_u$ and $p'_v$ denote the resulting normalized gap-index maps.
Then $p'_u(t)\equiv a_t-1 \pmod{w}$ and $p'_v(t)\equiv b_t-1 \pmod{w}$.
Put $\rho = w-1$.
For a normalized alignment $r'$, the position $t$ induces the edge 
\[
\bigl(p_v'(t)-r',\, p_u'(t)\bigr) = \bigl(b_t-1-r',\, a_t-1\bigr)
\]
in $\mathbb{Z}_w\times \mathbb{Z}_w$.

For the inequalities below, we compare vertex labels using their representatives in $\{0,\ldots,\rho\}$.
To prove strong connectivity, it suffices to choose $r'$ satisfying the following two conditions:
\begin{enumerate}
\item[(i)] every vertex $j$ has an incoming edge from either $\rho$ or a vertex smaller than $j$;
\item[(ii)] every vertex $i < \rho$ has an outgoing edge to a vertex larger than $i$.
\end{enumerate}

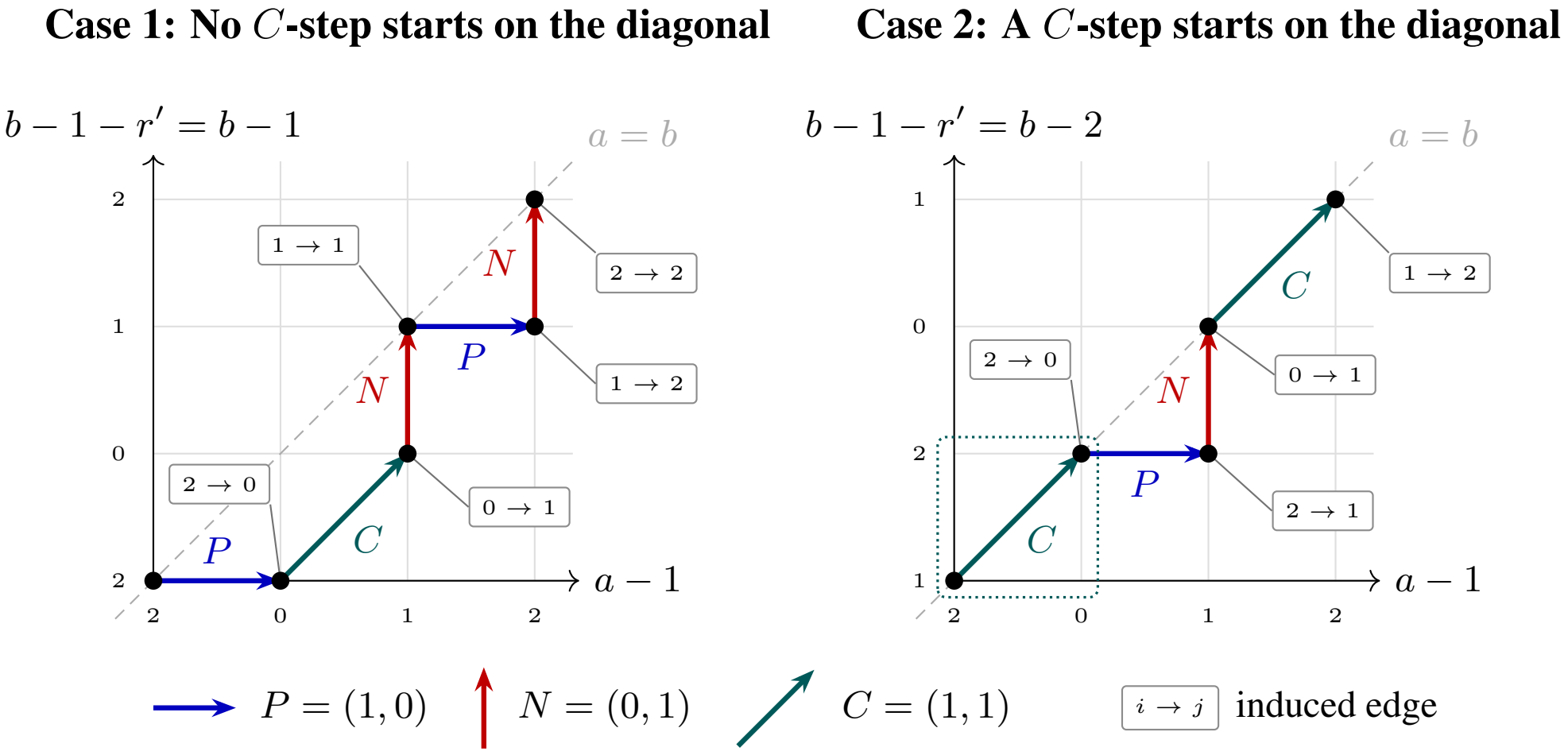
\begin{figure}[t]
\centering
\begin{tikzpicture}[
    scale=0.92,
    x=1.15cm,
    y=1.15cm,
    every node/.style={font=\small},
    gridline/.style={gray!25,thin},
    diagonal/.style={gray!65,densely dashed,thin},
    pstep/.style={blue!75!black,very thick,-{Stealth[length=2mm]}},
    nstep/.style={red!75!black,very thick,-{Stealth[length=2mm]}},
    cstep/.style={teal!70!black,very thick,-{Stealth[length=2mm]}},
    point/.style={circle,fill=black,inner sep=1.5pt},
    edgelabel/.style={draw=black!45,fill=white,rounded corners=1pt,inner sep=3pt,font=\tiny},
    leader/.style={black!55,thin}
]

\begin{scope}[shift={(0,0)}]
    \node[font=\bfseries] at (2.0,4.35)
        {Case 1: No~$C$-step starts on the diagonal};

    \foreach \x in {0,1,2,3} {
        \draw[gridline] (\x,0) -- (\x,3.3);
        \draw[gridline] (0,\x) -- (3.3,\x);
    }

    \node[below=3pt,font=\tiny] at (0,0) {$2$};
    \node[below=3pt,font=\tiny] at (1,0) {$0$};
    \node[below=3pt,font=\tiny] at (2,0) {$1$};
    \node[below=3pt,font=\tiny] at (3,0) {$2$};

    \node[left=3pt,font=\tiny] at (0,0) {$2$};
    \node[left=3pt,font=\tiny] at (0,1) {$0$};
    \node[left=3pt,font=\tiny] at (0,2) {$1$};
    \node[left=3pt,font=\tiny] at (0,3) {$2$};

    \draw[->,thin] (0,0) -- (3.35,0) node[right] {$a-1$};
    \draw[->,thin] (0,0) -- (0,3.35) node[above] {$b-1-r'=b-1$};
    \draw[diagonal] (-0.3,-0.3) -- (3.3,3.3)
       node[at end,above right] {$a=b$};

    \draw[pstep] (0,0) -- (1,0);
    \node[blue!75!black,above] at (0.50,0.02) {$P$};
    \coordinate (caseOneEndOne) at (1,0);
    \node[edgelabel,anchor=north] (caseOneEdgeOne) at (0.52,0.92) {$2 \to 0$};
    \draw[leader] (caseOneEndOne) -- (caseOneEdgeOne.south east);

    \draw[cstep] (1,0) -- (2,1);
    \node[teal!70!black,below right=-2pt] at (1.50,0.50) {$C$};
    \coordinate (caseOneEndTwo) at (2,1);
    \node[edgelabel,anchor=west] (caseOneEdgeTwo) at (2.48,0.58) {$0 \to 1$};
    \draw[leader] (caseOneEndTwo) -- (caseOneEdgeTwo.west);

    \draw[nstep] (2,1) -- (2,2);
    \node[red!75!black,left] at (1.98,1.50) {$N$};
    \coordinate (caseOneEndThree) at (2,2);
    \node[edgelabel,anchor=south east] (caseOneEdgeThree) at (1.62,2.48) {$1 \to 1$};
    \draw[leader] (caseOneEndThree) -- (caseOneEdgeThree.south east);

    \draw[pstep] (2,2) -- (3,2);
    \node[blue!75!black,below] at (2.50,1.98) {$P$};
    \coordinate (caseOneEndFour) at (3,2);
    \node[edgelabel,anchor=west] (caseOneEdgeFour) at (3.48,1.55) {$1 \to 2$};
    \draw[leader] (caseOneEndFour) -- (caseOneEdgeFour.west);

    \draw[nstep] (3,2) -- (3,3);
    \node[red!75!black,left] at (2.98,2.50) {$N$};
    \coordinate (caseOneEndFive) at (3,3);
    \node[edgelabel,anchor=north west] (caseOneEdgeFive) at (3.48,2.58) {$2 \to 2$};
    \draw[leader] (caseOneEndFive) -- (caseOneEdgeFive.north west);

    \foreach \p in {(0,0),(1,0),(2,1),(2,2),(3,2),(3,3)} {
        \node[point] at \p {};
    }
\end{scope}

\begin{scope}[shift={(6.3,0)}]
    \node[font=\bfseries] at (2.0,4.35)
        {Case 2: A~$C$-step starts on the diagonal};

    \foreach \x in {0,1,2,3} {
        \draw[gridline] (\x,0) -- (\x,3.3);
        \draw[gridline] (0,\x) -- (3.3,\x);
    }

    \node[below=3pt,font=\tiny] at (0,0) {$2$};
    \node[below=3pt,font=\tiny] at (1,0) {$0$};
    \node[below=3pt,font=\tiny] at (2,0) {$1$};
    \node[below=3pt,font=\tiny] at (3,0) {$2$};

    \node[left=3pt,font=\tiny] at (0,0) {$1$};
    \node[left=3pt,font=\tiny] at (0,1) {$2$};
    \node[left=3pt,font=\tiny] at (0,2) {$0$};
    \node[left=3pt,font=\tiny] at (0,3) {$1$};

    \draw[->,thin] (0,0) -- (3.35,0) node[right] {$a-1$};
    \draw[->,thin] (0,0) -- (0,3.35) node[above] {$b-1-r'=b-2$};
    \draw[diagonal] (-0.3,-0.3) -- (3.3,3.3)
       node[at end,above right] {$a=b$};

    \draw[cstep] (0,0) -- (1,1);
    \node[teal!70!black,below right=-2pt] at (0.50,0.50) {$C$};
    \coordinate (caseTwoEndOne) at (1,1);
    \node[edgelabel,anchor=south east] (caseTwoEdgeOne) at (0.92,1.58) {$2 \to 0$};
    \draw[leader] (caseTwoEndOne) -- (caseTwoEdgeOne.south east);

    \draw[pstep] (1,1) -- (2,1);
    \node[blue!75!black,below] at (1.50,0.98) {$P$};
    \coordinate (caseTwoEndTwo) at (2,1);
    \node[edgelabel,anchor=west] (caseTwoEdgeTwo) at (2.50,0.55) {$2 \to 1$};
    \draw[leader] (caseTwoEndTwo) -- (caseTwoEdgeTwo.west);

    \draw[nstep] (2,1) -- (2,2);
    \node[red!75!black,left] at (1.98,1.50) {$N$};
    \coordinate (caseTwoEndThree) at (2,2);
    \node[edgelabel,anchor=west] (caseTwoEdgeThree) at (2.52,1.62) {$0 \to 1$};
    \draw[leader] (caseTwoEndThree) -- (caseTwoEdgeThree.west);

    \draw[cstep] (2,2) -- (3,3);
    \node[teal!70!black,below right=-2pt] at (2.50,2.50) {$C$};
    \coordinate (caseTwoEndFour) at (3,3);
    \node[edgelabel,anchor=north west] (caseTwoEdgeFour) at (3.42,2.58) {$1 \to 2$};
    \draw[leader] (caseTwoEndFour) -- (caseTwoEdgeFour.north west);

    \foreach \p in {(0,0),(1,1),(2,1),(2,2),(3,3)} {
        \node[point] at \p {};
    }

    \draw[teal!70!black,densely dotted,semithick,rounded corners=2pt]
        (-0.13,-0.13) rectangle (1.13,1.13);
\end{scope}

\begin{scope}[shift={(0,-1.0)}]
    \draw[pstep] (0,0) -- (0.65,0);
    \node[right] at (0.72,0) {$P=(1,0)$};

    \draw[nstep] (2.60,-0.32) -- (2.60,0.32);
    \node[right] at (2.75,0) {$N=(0,1)$};

    \draw[cstep] (4.60,-0.30) -- (5.20,0.30);
    \node[right] at (5.30,0) {$C=(1,1)$};

    \node[edgelabel] at (8.00,0) {$i \to j$};
    \node[right] at (8.40,0) {induced edge};
\end{scope}

\end{tikzpicture}

\caption{
Two examples of the lattice-path construction in the proof of
Lemma~\ref{lem:strongly-connected-shift}.
In both panels, the step ending at the lattice point $(a,b)$ induces the edge $(b-1-r', a-1)$,  with all labels interpreted in $\mathbb{Z}_w$.
In Case~1, no $C$-step starts on the diagonal, so the chosen cut gives $r' = 0$.
In Case~2, the dotted rectangle indicates that the cut is taken immediately before a $C$-step starting on the diagonal, so that this $C$-step becomes the first step; the chosen normalized alignment is $r' = 1$.
The boxed labels show the induced edges, and the leader lines connect them to their corresponding path vertices.
}
\label{fig:lattice-path-induced-edges}
\end{figure}

Indeed, condition~(i) implies by induction on $j$ that every vertex $j$ is reachable from $\rho$.
Condition~(ii) implies that every vertex can reach $\rho$, since the vertex labels strictly increase along the selected edges until $\rho$ is reached.
Figure~\ref{fig:lattice-path-induced-edges} illustrates this construction in the two cases considered below.

\medskip
\noindent
\textbf{Case 1.}
Suppose that no $C$-step starts on the diagonal, and take $r' = 0$.

For each $j\in\{0,\ldots,\rho\}$, the step corresponding to the position of the $(j+1)$st occurrence of $1$ in $u$ ends at $(j+1,b)$.
If it is a $P$-step, then $b\leq j$, since its initial point $(j,b)$ satisfies $j\geq b$.
If it is a $C$-step, then its initial point is $(j,b-1)$, which satisfies $j\geq b-1$ and does not lie on the diagonal; hence $b\leq j$.
Hence, it induces the edge $(b-1, j)$, whose tail is $\rho$ if $b = 0$ and is smaller than $j$ otherwise.
Thus, condition~(i) holds.

For each $i < \rho$, the step corresponding to the position of the $(i+1)$st occurrence of $1$ in $v$ ends at $(a,i+1)$.
Since the path satisfies $a\geq b$ at every lattice point, we have $a\geq i+1$.
If $a > i+1$, it induces the edge $(i, a-1)$, whose head is larger than $i$.
If $a = i+1$, the step ends at the diagonal point $(i+1,i+1)$; it cannot be a $C$-step, since a $C$-step ending on the diagonal also starts on it, and hence it is an $N$-step.
Since $i < w-1$, the $(i+2)$nd occurrence of $1$ in $v$ comes later, so the next element of $R$ in this linear order exists.
The step corresponding to this element cannot be an $N$-step, because it would end at $(i+1,i+2)$, which violates $a\geq b$, and it cannot be a $C$-step by the assumption of Case~1.
It is therefore a $P$-step and induces the edge $(i, i+1)$.
Thus, condition~(ii) also holds.

\medskip
\noindent
\textbf{Case 2.} 
Suppose that some $C$-step starts on the diagonal.

Viewing the step sequence again as cyclic, cut it immediately before such a $C$-step, so that this step becomes the first step of the resulting lattice path.
Because the new cut is made at a point of height zero, cyclically shifting the step sequence at this point preserves the property that $a\geq b$ at every lattice point.
Reindex the occurrences of $1$ in each word according to this new linear order, redefine $p_u',p_v',a_t,b_t$ accordingly, and take $r' = 1$.
Since the first step is a $C$-step, every $t\in R$ satisfies $a_t \geq 1$ and $b_t \geq 1$, and induces the edge $(b_t-2, a_t-1)$.

For each $j\in\{0,\ldots,\rho\}$, the step corresponding to the position of the $(j+1)$st occurrence of $1$ in $u$ ends at $(j+1,b)$, where $1\leq b\leq j+1$.
Therefore, it induces the edge $(b-2, j)$, whose tail is $\rho$ if $b = 1$ and is smaller than $j$ otherwise.
Thus, condition~(i) holds.

For each $i < \rho$, the step corresponding to the position of the $(i+2)$nd occurrence of $1$ in $v$ exists because $i+2\leq w$, and ends at $(a,i+2)$.
Since every lattice point $(a,b)$ on the path satisfies $a\geq b$, the step induces the edge $(i, a-1)$, whose head is larger than $i$.
Thus, condition~(ii) also holds.
\medskip

Thus, conditions~(i) and~(ii) hold, so every vertex can reach $\rho$ and is reachable from $\rho$.
Hence, the transport multigraph is strongly connected for the normalized gap indexing and the chosen alignment $r' \in \{0,1\}$.

It remains to translate the result back to the original gap indexing.
The normalized and original indexings assign labels to the same cyclically ordered occurrences of $1$, differing only in their choices of the initial occurrence.
Hence, there exist $c_u,c_v\in\mathbb{Z}_w$ such that $p_u(t) = p'_u(t)+c_u$ and $p_v(t) = p'_v(t)+c_v$ for every $t\in\mathbb{Z}_n$, and set
\[
r = r'+c_v-c_u \pmod{w}.
\]
Then, for each $t\in\mathbb{Z}_n$, the edge induced with respect to the original gap indexing satisfies
\[
\bigl(p_v(t)-r,\, p_u(t)\bigr) = \bigl(p'_v(t)-r'+c_u,\, p'_u(t)+c_u\bigr).
\]
Thus, translating every vertex by $c_u$ while keeping each edge index $t$ fixed gives an isomorphism from the transport multigraph obtained from the normalized gap indexing and alignment $r'$ to $G_r$, and hence $G_r$ is strongly connected.
\end{proof}

\begin{remark}\label{rem:shift-values}
Once the set $R$ has been constructed, one linear scan computes the values assigned to the steps, a position of minimum prefix sum, and whether a $C$-step starts at height zero after the corresponding cut.
The normalized alignment is $0$ if no such $C$-step exists and $1$ otherwise.
Translating the normalized indices back to the original gap indexing then yields the required alignment.
Thus, a strongly connected alignment can be found in $O(n)$ time without testing all $w$ alignments.
\end{remark}

\section{Routing the gap discrepancy}

Recall that, under our sign convention, vertices with $d_i < 0$ are supply vertices and vertices with $d_i > 0$ are demand vertices.

\begin{lemma}[Integral flow for a balanced demand vector]
\label{lem:balanced-routing}
Let $G = (V,E)$ be a strongly connected directed multigraph with $|V| = w$, and let $d = (d_i)_{i\in V}$ be an integer vector satisfying
\[
\sum_{i\in V} d_i = 0.
\]
Define the total demand by
\[
D = \sum_{\substack{i\in V\\ d_i>0}} d_i = \sum_{\substack{i\in V\\ d_i<0}} (-d_i).
\]
Then there exists a nonnegative integral flow $f \colon E \to \mathbb{Z}_{\geq 0}$ with demand vector $d$ such that
\[
\sum_{e\in E} f(e) \leq D(w-1).
\]
\end{lemma}

\begin{proof}
If $D = 0$, then $d = 0$, and the zero flow satisfies the conclusion.
Assume now that $D > 0$.
Regard the supplies and demands as collections of unit tokens, and choose a bijection between the $D$ supply tokens and the $D$ demand tokens.
For each matched pair, send one unit of flow along a shortest directed path from its supply vertex to its demand vertex.
Such a path exists because $G$ is strongly connected and has length at most $w-1$, since a shortest path is simple.
Summing these unit flows gives a nonnegative integral flow with demand vector $d$.
Since the $D$ paths each have length at most $w-1$,
\[
\sum_{e\in E} f(e) \leq D(w-1).
\]
\end{proof}

\begin{theorem}[Bounds in terms of Hamming weight]
\label{thm:weight-bound}
Let $u,v\in\{0,1\}^n$ have the same Hamming weight $w$, where $1\leq w\leq n$.
Then
\[
K_0(u,v) \leq (w-1)(n-w).
\]
Consequently,
\[
L_0(u,v)\leq n+(w-1)(n-w).
\]
\end{theorem}

\begin{proof}
Choose $r$ as in Lemma~\ref{lem:strongly-connected-shift} and let $d = d^{(r)}$, so that $\sum_{i\in\mathbb{Z}_w} d_i = 0$.
Moreover, $d_i > 0$ implies $d_i\leq \beta_{i+r}$, and therefore the total demand satisfies
\[
D = \sum_{\substack{i\in\mathbb{Z}_w\\ d_i>0}} d_i \leq \sum_{i\in\mathbb{Z}_w} \beta_{i+r} = n-w.
\]
Lemma~\ref{lem:balanced-routing} gives a nonnegative integral flow $x$ on $G_r$ with demand vector $d$ such that
\[
\operatorname{cost}(x) \leq D(w-1) \leq (n-w)(w-1).
\]
Regarding $x$ as an insertion vector, Lemma~\ref{lem:insertion-flow-equivalence} gives $I_x(u)\sim_{\mathrm{cyc}} I_x(v)$, while the identification in Section~\ref{sec:definitions} gives $\operatorname{wt}(x) = \operatorname{cost}(x)$.
Hence,
\[
K_0(u,v) \leq (w-1)(n-w).
\]
The bound on $L_0(u,v)$ follows from $L_0(u,v) = n+K_0(u,v)$.
\end{proof}

\begin{proof}[of Theorem~\ref{thm:global-bound}]
If $w = 0$, then $u = v = 0^n$, so the zero insertion vector is feasible and $K_0(u,v) = 0$.
For $1\leq w\leq n$, Theorem~\ref{thm:weight-bound} gives $K_0(u,v)\leq (w-1)(n-w)$.
The two factors are nonnegative integers with sum $n-1$, so
\[
(w-1)(n-w) \leq \left\lfloor\frac{(n-1)^2}{4}\right\rfloor.
\]
The common output length follows from $L_0(u,v) = n+K_0(u,v)$.
\end{proof}

The corresponding estimate for simultaneous $1$-insertion follows by complementation.
For a binary word $z$, let $\overline{z}$ denote its bitwise complement.

\begin{corollary}
\label{cor:one-insertion}
Let $u,v\in\{0,1\}^n$ have the same Hamming weight $w$.
\begin{enumerate}
\item If $0\leq w\leq n-1$, then
\[
K_1(u,v) \leq w(n-w-1).
\]
\item For every $0\leq w\leq n$,
\[
K_1(u,v) \leq \left\lfloor\frac{(n-1)^2}{4}\right\rfloor.
\]
\end{enumerate}
\end{corollary}

\begin{proof}
For every binary word $z$ and every insertion vector $x$,
\[
\overline{I_x^{(1)}(z)} = I_x(\overline{z}).
\]
Since complementation commutes with cyclic rotations, $K_1(u,v) = K_0(\overline{u},\overline{v})$.
If $0\leq w\leq n-1$, then $\overline{u}$ and $\overline{v}$ have Hamming weight $n-w \geq 1$, and Theorem~\ref{thm:weight-bound} gives
\[
K_1(u,v) = K_0(\overline{u},\overline{v}) \leq ((n-w)-1)w = w(n-w-1).
\]
Applying Theorem~\ref{thm:global-bound} instead gives
\[
K_1(u,v) = K_0(\overline{u},\overline{v}) \leq \left\lfloor\frac{(n-1)^2}{4}\right\rfloor.
\]
\end{proof}

\section{Asymptotic sharpness of the worst-case bound}

The following family gives a product-form lower bound $(p-1)(q-1)$. 
Taking $p$ and $q$ as close as possible subject to $p+q = n$ then yields the quadratic lower bound in Corollary~\ref{cor:asymptotic-sharpness}.

\begin{lemma}  
\label{lem:lower-bound-family}  
Let $p,q\geq 2$, and put 
\[
u = 0^{p-1}101^{q-1} \qquad\text{and}\qquad v = 0^p1^q.
\] 
Then $K_0(u,v) = (p-1)(q-1)$.
\end{lemma}  
\begin{proof}
Both words have length $n = p+q$ and Hamming weight $q$, so the gap indices and the vertices of $G_r$ are indexed by $\mathbb{Z}_q$.
Their cyclic $0$-gap vectors are
\[
\alpha = (1,\underbrace{0,\ldots,0}_{q-2 \text{ entries}},p-1) \qquad\text{and}\qquad \beta = (\underbrace{0,\ldots,0}_{q-1 \text{ entries}},p).
\]

Fix $r\in\mathbb{Z}_q$, and write $d = d^{(r)}$.
With the left-to-right indexing of Section~\ref{sec:definitions}, we have
\[
p_u(t) = \begin{cases}
q-1, & 0\leq t < p-1,\\
0, & p-1\leq t \leq p,\\
t-p, & p+1\leq t\leq p+q-1,
\end{cases}
\]
and
\[
p_v(t) = \begin{cases}
q-1, & 0\leq t < p,\\
t-p, & p\leq t\leq p+q-1.
\end{cases}
\]
Recall that position $t$ induces the edge $(p_v(t)-r,p_u(t))$.
For $p\leq t \leq p+q-1$, the position $t$ induces the edge
\[
e_t^{(r)} = (t-p-r,t-p).
\]
Hence, these positions induce the edges $(i,i+r)$, one for each $i\in\mathbb{Z}_q$.
Put $\kappa = q-1-r$.
The positions $0\leq t<p-1$ induce $p-1$ additional copies of the edge $(\kappa,q-1)=(\kappa,\kappa+r)$, while $t=p-1$ induces the edge $(\kappa,0)$.
We call the edges of the form $(i,i+r)$, including the parallel copies with tail $\kappa$, regular, and call $(\kappa,0)$ exceptional.
Thus, $\kappa$ is the tail of $p$ regular edges, and every other vertex is the tail of exactly one regular edge.

For the remainder of the proof, we identify $r$ with its representative in $\{0,\ldots,q-1\}$.
We first determine which alignments admit a feasible flow.

Suppose that $g=\gcd(r,q)>1$, and let
\[
S = \{i\in\mathbb{Z}_q : i\equiv q-1\pmod{g}\},
\]
the residue class containing $\kappa$ modulo $g$.
Every regular edge has both endpoints in the same residue class modulo $g$, so no regular edge enters or leaves $S$.
Moreover, $\kappa\in S$ and $0\notin S$, so the exceptional edge leaves $S$.
Since the only nonzero demand entries in $S$ occur at $\kappa$ and $q-1$,
\[
\sum_{i\in S} d_i = p-(p-1) = 1.
\]
Summing the balance equations over $S$ cancels the contributions of all edges internal to $S$ and gives
\[
\sum_{i\in S} d_i = \sum_{\substack{e:\operatorname{head}(e)\in  S\\ \operatorname{tail}(e)\notin S}} f(e) - \sum_{\substack{e: \operatorname{tail}(e)\in S\\ \operatorname{head}(e)\notin S}} f(e).
\]
Since no edge enters $S$, the right-hand side is nonpositive, whereas the left-hand side equals $1$, a contradiction.
Thus no feasible flow exists when $\gcd(r,q)>1$.

Now suppose that $\gcd(r,q)=1$.
Repeated addition of $r$ then visits every element of $\mathbb{Z}_q$, so, after parallel copies are identified, the regular edges form a single directed cycle through all $q$ vertices.
In particular, $G_r$ is strongly connected, so all shortest-path distances used below are finite.
The exceptional edge is $(\kappa,0)$.

If $r=q-1$, then $\kappa=0$ and
\[
d_i = \begin{cases}
p-1, & i=0,\\
-(p-1), & i=q-1,\\
0, & \text{otherwise}.
\end{cases}
\]
If $r \neq q-1$, then $1 \leq r \leq q-2$, so $\kappa \notin \{0,q-1\}$, and
\[
d_i = \begin{cases}
p, & i=\kappa,\\
-1, & i=0,\\
-(p-1), & i=q-1,\\
0, & \text{otherwise}.
\end{cases}
\]

Every vertex other than $\kappa$ has exactly one outgoing edge, namely a regular edge.
Starting at $q-1$, every vertex encountered before $\kappa$ has a unique outgoing edge that is regular.
Hence, every directed path starting at $q-1$ follows regular edges until it first reaches $\kappa$, and after $k$ such steps it is at $q-1+kr$.
The condition $q-1+kr\equiv\kappa = q-1-r \pmod{q}$ is equivalent to
\[
(k+1)r\equiv 0 \pmod{q},
\]
and since $\gcd(r,q) = 1$, the least $k\geq 0$ satisfying it is $k = q-1$.

To obtain a lower bound on the cost of any feasible flow, we use the shortest-path distances to $\kappa$ as a potential.
For $i\in\mathbb{Z}_q$, let $\delta(i)$ denote the length of a shortest directed path from $i$ to $\kappa$ in $G_r$.
In particular, the preceding observation gives $\delta(q-1) = q-1$.
Moreover, the shortest-path distances satisfy
\[
\delta(\operatorname{tail}(e)) - \delta(\operatorname{head}(e)) \leq 1,
\]
for every edge $e\in E(G_r)$, since prepending $e$ to a shortest directed path from $\operatorname{head}(e)$ to $\kappa$ yields a directed walk from $\operatorname{tail}(e)$ to $\kappa$.

Let $f$ be any feasible flow on $G_r$.
Multiplying the preceding inequality by $f(e)$ and summing over $e\in E(G_r)$ yields
\begin{align*}
\operatorname{cost}(f) &=\sum_{e\in E(G_r)}f(e)\\
&\geq \sum_{e\in E(G_r)} f(e) \bigl(\delta(\operatorname{tail}(e)) - \delta(\operatorname{head}(e))\bigr)\\
&= - \sum_{i\in\mathbb{Z}_q}d_i\delta(i),
\end{align*}
where the last equality follows from the balance equations.

Since $\delta(\kappa)=0$, if $r\neq q-1$, then
\[
-\sum_{i\in\mathbb{Z}_q}d_i\delta(i) = (p-1)\delta(q-1)+\delta(0) \geq (p-1)(q-1).
\]
If $r=q-1$, then $\kappa=0$, and
\[
-\sum_{i\in\mathbb{Z}_q}d_i\delta(i) = (p-1)\delta(q-1) = (p-1)(q-1).
\]
Thus, for every alignment $r \in \mathbb Z_q$, either no feasible flow exists or every feasible flow has cost at least $(p-1)(q-1)$.
Therefore, Corollary~\ref{cor:minimum-flow-characterization} gives
\[
K_0(u,v) \geq (p-1)(q-1).
\]

Finally, define an insertion vector $x = (x_t)_{t\in\mathbb{Z}_n} \in{\mathbb{Z}_{\geq 0}}^n$ by $x_t = p-1$ for $p\leq t\leq p+q-2$ and $x_t = 0$ otherwise. 
Then 
\[
I_x(u) = 0^{p-1}10^{p}(10^{p-1})^{q-2}1 \qquad\text{and}\qquad I_x(v) = 0^{p}(10^{p-1})^{q-1}1, 
\]
so the cyclic $0$-gap sequences of both words are cyclic rotations of $(p,p-1,\ldots,p-1)$, and both words are cyclic shifts of $(10^{p-1})^{q-1}10^{p}$.
Hence $I_x(u)\sim_{\mathrm{cyc}}I_x(v)$, and therefore 
\[
K_0(u,v)\leq \operatorname{wt}(x) = (p-1)(q-1).
\]
\end{proof}

\begin{example}
\label{ex:lower-bound}
Let $n=6$ and $p=q=3$.
Then $u=001011$ and $v=000111$, as illustrated in Figure~\ref{fig:insertion-flow-example}.
Here $\alpha=(1,0,2)$, $\beta=(0,0,3)$, and the alignment $r=2$ gives the demand vector $d=(2,0,-2)$.
Routing two units along $2 \to 1 \to 0$ gives $x=(0,0,0,2,2,0)$ and hence $I_x(u)\sim_{\mathrm{cyc}} I_x(v)$.
\end{example}

\begin{corollary}[Worst-case asymptotics]
\label{cor:asymptotic-sharpness}
For every $n\geq4$,
\[
\left\lfloor\frac{(n-2)^2}{4}\right\rfloor \leq M_0(n) \leq \left\lfloor\frac{(n-1)^2}{4}\right\rfloor.
\]
In particular,
\[
M_0(n) = \frac{n^2}{4}+O(n).
\]
\end{corollary}

\begin{proof}
Put
\[
p = \left\lfloor\frac{n}{2}\right\rfloor, \qquad q = \left\lceil\frac{n}{2}\right\rceil.
\]
Then $p+q=n$, and since $n\geq4$, we have $p,q\geq 2$.
Thus, Lemma~\ref{lem:lower-bound-family} applies to $u_n = 0^{p-1}101^{q-1}$ and $v_n = 0^p1^q$, giving
\[
K_0(u_n,v_n) = (p-1)(q-1) = \left\lfloor\frac{(n-2)^2}{4}\right\rfloor.
\]
Hence
\[
M_0(n)\geq \left\lfloor\frac{(n-2)^2}{4}\right\rfloor.
\]
The upper bound follows from Theorem~\ref{thm:global-bound}.
\end{proof}

Thus, the leading constant $1/4$ in the worst-case upper bound in Theorem~\ref{thm:global-bound} is optimal.

\begin{remark}
Lemma~\ref{lem:lower-bound-family} also shows that Theorem~\ref{thm:weight-bound} is nearly sharp for each fixed weight.
Indeed, for $2\leq w\leq n-2$, taking $q = w$ and $p = n-w$ in Lemma~\ref{lem:lower-bound-family} gives words of length $n$ and Hamming weight $w$ with $K_0(u,v) = (w-1)(n-w-1)$, which differs from the upper bound $(w-1)(n-w)$ by $w-1$.
\end{remark}

\begin{remark}
The same family also gives the corresponding lower bound for simultaneous $1$-insertion.
Indeed, complementation converts simultaneous $1$-insertion into simultaneous $0$-insertion, so $K_1(u,v) = K_0(\overline{u},\overline{v})$.

For a binary word $z = z_0z_1\cdots z_{n-1}$, let $\operatorname{rev}(z) = z_{n-1}z_{n-2}\cdots z_0$ denote its reversal.
Let $z,z'\in\{0,1\}^n$ have the same Hamming weight.
Reversal preserves the minimum number of simultaneous $0$-insertions.
Indeed, given an insertion vector $x = (x_0,\ldots,x_{n-1})$, define $x' = (x'_0,\ldots,x'_{n-1})$ by
\[
x'_t = x_{n-2-t}\quad(0\leq t\leq n-2), \qquad x'_{n-1} = x_{n-1}.
\]
Then $\operatorname{rev}(I_x(z)) \sim_{\mathrm{cyc}} I_{x'}(\operatorname{rev}(z))$.
Since $A\sim_{\mathrm{cyc}} B$ implies $\operatorname{rev}(A)\sim_{\mathrm{cyc}}\operatorname{rev}(B)$, the map $x\mapsto x'$ is a weight-preserving bijection between feasible insertion vectors before and after reversal, and therefore $K_0(z,z') = K_0\bigl(\operatorname{rev}(z),\operatorname{rev}(z')\bigr)$.

For the words $u = 0^{p-1}101^{q-1}$ and $v = 0^p1^q$ in Lemma~\ref{lem:lower-bound-family}, we have $\operatorname{rev}(\overline{u}) = 0^{q-1}101^{p-1}$ and $\operatorname{rev}(\overline{v}) = 0^q1^p$.
Thus, complementation converts the $1$-insertion problem for $(u,v)$ into the $0$-insertion problem for $(\overline{u}, \overline{v})$.
Reversal then converts the pair $(\overline{u}, \overline{v})$ into the family of Lemma~\ref{lem:lower-bound-family} with $p$ and $q$ interchanged.
Therefore, by complementation and reversal invariance, 
\[
K_1(u,v) = K_0(\overline{u},\overline{v}) = K_0\bigl(\operatorname{rev}(\overline{u}),\operatorname{rev}(\overline{v})\bigr) = (q-1)(p-1) = (p-1)(q-1).
\]
\end{remark}

\section{Algorithmic construction}
\label{sec:algorithm}

The proof of Theorem 5.2 yields an $O(nw)$-time algorithm that constructs $x \in {\mathbb{Z}_{\geq 0}}^n$ satisfying $I_x(u) \sim_{\mathrm{cyc}} I_x(v)$ and $\operatorname{wt}(x) \leq (w-1)(n-w)$.
The resulting insertion vector need not have minimum weight.
The cases $w=0$ and $w=n$ are immediate, so assume $1\leq w\leq n-1$.

First, implement the construction in the proof of Lemma~\ref{lem:strongly-connected-shift}. 
Construct the set $R$, choose a minimum-prefix-sum cut of the cyclic step sequence indexed by $R$, and, when necessary, move the cut to a $C$-step starting at height zero. 
By Remark~\ref{rem:shift-values}, this gives an alignment $r\in\mathbb{Z}_w$ for which $G_r$ is strongly connected in $O(n)$ time.

Compute $e_t^{(r)} = (p_v(t)-r,p_u(t))$ for each $t\in\mathbb{Z}_n$, and store, for each vertex $i$, the list of positions $t$ with $\operatorname{tail}(e_t^{(r)}) = i$.
This gives adjacency lists of $G_r$ in $O(n)$ time and space.
Although parallel edges are interchangeable for shortest-path search, we retain their position labels so that each edge on a selected path identifies the component $x_t$ to update.

Let $d = d^{(r)}$, that is, $d_i = \beta_{i+r}-\alpha_i$ for each $i\in\mathbb{Z}_w$, and initialize $x$ as the zero vector in ${\mathbb{Z}_{\geq 0}}^n$.
We then route the supplies to the demands as in the proof of Lemma~\ref{lem:balanced-routing}.
For each supply vertex, perform one breadth-first search in $G_r$, recording for each reached vertex the position $t$ of the edge through which it is first reached.
Use the resulting predecessor tree to route flow to demand vertices along shortest directed paths, each time sending the smaller of the residual supply and residual demand and adding this amount to $x_t$ for every position $t$ on the path.
Since the edges have no capacity constraints and $G_r$ does not change during the routing process, the same predecessor tree may be reused for all demand vertices served by a fixed supply vertex.
This produces a nonnegative integral flow $x$ on $G_r$ with demand vector $d$.
Each unit of flow is routed along a path of length at most $w-1$, and the total amount of flow routed equals the total demand, which is at most $n-w$.
Therefore, as in the proof of Theorem~\ref{thm:weight-bound}, $\operatorname{cost}(x)\leq (w-1)(n-w)$.
By Lemma~\ref{lem:insertion-flow-equivalence}, $I_x(u)\sim_{\mathrm{cyc}}I_x(v),$ and by the identification in Section~\ref{sec:definitions}, 
\[
\operatorname{wt}(x) = \operatorname{cost}(x)\leq (w-1)(n-w).
\]

It remains to bound the running time. The alignment, the gap-index maps, the adjacency lists, and the demand vector are computed in $O(n)$ time.
Since $G_r$ has $w$ vertices and $n$ edges, and at most one breadth-first search is performed for each supply vertex, all breadth-first searches together take
\[
O\bigl(w(n+w)\bigr) = O(nw)
\]
time.
If $d = 0$, no routing is needed.
Otherwise, let $a$ and $b$ be the initial numbers of supply and demand vertices, respectively.
Each routing operation exhausts at least one of these vertices, and the final operation exhausts one of each.
Hence, in this case, at most $a + b - 1 \leq w - 1$ paths are routed.
Since each such path has length at most $w-1$, all path updates together take $O(w^2)$ time, which is contained in $O(nw)$ because $w\leq n$.
Thus, the entire construction runs in $O(nw)$ time and uses $O(n)$ space, including the output vector.
Moreover, every component satisfies $0\leq x_t\leq n-w$, since the total routed demand is at most $n-w$.
The time and space bounds are stated in the standard word-RAM model, where arithmetic on integers of $O(\log n)$ bits takes constant time.

\section{Concluding remarks}

We have obtained the weight-dependent bound $K_0(u,v) \leq (w-1)(n-w)$ by showing that the transport multigraph is strongly connected for a suitable cyclic alignment and routing the gap discrepancy in this graph.
Lemma~\ref{lem:lower-bound-family} shows that the resulting worst-case quadratic bound has optimal leading constant $1/4$.
The constructive proof gives an $O(nw)$-time insertion algorithm.

The bounds on $M_0(n)$ in Corollary~\ref{cor:asymptotic-sharpness} leave a gap of order $n$.
Determining the lower-order terms in $M_0(n)$, or finding an exact formula, remains open.
It would also be useful to obtain quantitative bounds for the unrestricted model, in which both $0$s and $1$s may be inserted, and to decide whether a minimum-weight insertion vector can be found in $O(nw)$ time.

\section*{AI Disclosure}

Microsoft Copilot was used to assist with language editing and typesetting throughout the manuscript, computational checks of finite cases, and the examination and refinement of mathematical arguments and proofs, particularly in Sections 4 and 6.
All AI-assisted mathematical content was independently checked and verified by the author, who fully understands the proofs and takes full responsibility for the correctness, originality, attribution and presentation of the manuscript.

\bibliographystyle{abbrvnat}
\bibliography{references}

\end{document}